\documentclass{article}

\usepackage{graphicx} 
\usepackage{amsmath} 
\usepackage{amsfonts} 
\usepackage{amsthm} 
\usepackage{xcolor} 
\usepackage{paralist} 
\usepackage{verbatim} 
\usepackage{amssymb} 
\usepackage[shortlabels]{enumitem} 
\usepackage[colorlinks=true,linkcolor=blue]{hyperref} 
\usepackage{circuitikz} 
\usepackage{tikz-cd} 
\usepackage{adjustbox} 

\usepackage[sorting=none,
            backend=biber,
			style=numeric,
			isbn=false,
			doi=false
			]{biblatex}
\DeclareNameAlias{author}{family-given}			
\usepackage[most]{tcolorbox}

\newtheorem*{maintheorem}{Main Theorem}

\tcolorboxenvironment{maintheorem}{
    colback=black!3,
    colframe=black,
    boxrule=0.6pt,
    arc=2pt,
    left=8pt,
    right=8pt,
    top=4pt,
    bottom=4pt,
    before skip=12pt,
    after skip=12pt,
    breakable
}

\newcommand*{\Col}[2]{{\mathrm{Col}(#1,#2)}}
\newcommand*{\Lev}[2]{{\mathrm{Col}(#1,{<}#2)}}
\newcommand*{\R}{\mathbb{R}}
\newcommand*{\uB}{\mathsf{uB}}

\newcommand*{\AD}{\mathsf{AD}}

\newcommand*{\ZFC}{\mathsf{ZFC}}

\newcommand*{\rest}{{\upharpoonright}}

\newcommand*{\CuB}{\mathcal{C}_{\uB}}

\newcommand*{\forces}{\Vdash}

\DeclareMathOperator{\id}{id}
\DeclareMathOperator{\dom}{dom}

\DeclareMathOperator{\Ord}{Ord}

\DeclareMathOperator{\range}{range}
\DeclareMathOperator{\crit}{crit}

\DeclareMathOperator{\Hom}{Hom}

\DeclareMathOperator{\ot}{ot}
\DeclareMathOperator{\sprt}{sprt}
\DeclareMathOperator{\Ult}{Ult}

\DeclareMathOperator{\CDM}{CDM}
\DeclareMathOperator{\Fix}{Fix}
\DeclareMathOperator{\col}{col}

\newtheorem{theorem}{Theorem}[section]
\newtheorem{corollary}[theorem]{Corollary}
\newtheorem{lemma}[theorem]{Lemma}

\newtheorem{fact}[theorem]{Fact}
\newtheorem{proposition}[theorem]{Proposition}
\newtheorem{claim}{Claim}[theorem]

\theoremstyle{definition}
\newtheorem{definition}[theorem]{Definition}
\newtheorem{remark}[theorem]{Remark}

\newtheorem*{remark*}{Remark}

\title{Weak Sealing for the Chang-plus Model over uB}
\author{Lukas Koschat} 
\date{December 2026}

\begin{document}

\maketitle

\tableofcontents

\begin{abstract}
    Assuming two supercompact cardinals and a proper class of Woodin cardinals, we show that the Chang-plus model over uB is a model of the Axiom of Determinacy, the sets of reals of the model are exactly the universally Baire sets of reals of $V$, $\omega_1$ is supercompact in the model, and the model has the same theory as the Chang-plus model over uB of any set forcing extension.
\end{abstract}

\section{Introduction}

Shoenfield's absoluteness tells us that the truth of $\Sigma^1_2$-statements cannot be changed by forcing.
By \textcite{MartinSteel1989}, the same is true for projective statements, assuming a proper class of Woodin cardinals.\footnote{For the remainder of this introduction, we assume the existence of a proper class of Woodin cardinals without further mention.} 
Woodin (see \textcite{Larson2004StationaryTower}) proved that this absoluteness phenomenon extends to the theory of $L(\R)$, the minimal proper class inner model that contains all reals.
The same argument works for $L(\R,A)$ where $A$ is a universally Baire set of reals.
A natural question arose: Does this generic absoluteness phenomenon generalize to $L(\uB)$, the minimal proper class inner model that contains all universally Baire sets?
Woodin's Sealing Axiom formalizes this generic absoluteness phenomenon for $L(\uB)$ in terms of elementary embeddings.
In \cite{Larson2004StationaryTower}, Woodin proves that Sealing holds after collapsing the powerset of a supercompact cardinal to $\aleph_0$.
The question whether large cardinals imply Sealing remained open.
In fact, Woodin conjectured that large cardinals would not imply Sealing, when he formalized the Ultimate-L conjecture (see \cite{Woodin2017} and \cite{Woodin2019}).
However, in recent groundbreaking work \textcite{Poveda2026UltimateL} shows that Sealing holds if one assumes a supercompact cardinal and a proper class of Woodin cardinals.
In fact, Poveda proves a stronger assertion, known as Tower Sealing, for the stationary tower at a supercompact. 
In our main theorem we use this instance of Tower Sealing to get a generic absoluteness result for a model that substantially extends $L(\uB)$:
\begin{maintheorem}
Suppose there are two supercompact cardinals and a proper class of Woodin cardinals.
Then, Weak Sealing holds for the Chang-plus model over uB.
In particular, the Chang-plus model over uB of any set forcing extension of $V$ is a model of the Axiom of Determinacy, the sets of reals of the model are exactly the universally Baire sets of reals of the ambient forcing extension, and $\omega_1$ is supercompact in the model.
\end{maintheorem}
The Chang model over uB is the minimal proper class inner model that contains all universally Baire sets and is closed under countable sequences (see Definition \ref{chang-def}).
The Chang-plus model over uB further extends this model by introducing predicates for the club filters of $V$ (see Definition \ref{chang-plus-def}).
The generic absoluteness of the main theorem is called ``weak'', since we do not provide elementary embeddings but only prove elementary equivalence in the appropriate language, which adds constants for uB sets.
The precise statement of Weak Sealing for the Chang-plus model is given in Definition \ref{chang-plus-weak-sealing-def}, and the main theorem is Theorem \ref{chang-plus-weak-sealing-thm}.

The Chang model, i.e. the minimal proper class inner model that is closed under countable sequences, was introduced in \cite{Chang1971}.
In \cite{Larson2004StationaryTower}, Woodin proved a generic absoluteness result for the Chang model.
Using hod mice with a Woodin cardinal that is a limit of Woodin cardinals, \textcite{GS2026} showed that the Chang model is a model of determinacy.
\textcite{GMS2026} partially generalized the work done in \cite{GS2026} to analyze certain Chang-plus model variants.
Assuming a hod mouse with a measurable Woodin cardinal, \textcite{Steel2023GappoSargsyan} obtained a version of the result from \cite{GS2026} for the Chang-plus model.
\textcite{WoodinDGA} shows how to obtain a universally Baire set that serves as a sharp for the Chang-plus model, assuming the existence of a proper class of Woodin cardinals that are limits of Woodin cardinals.
Woodin's result implies that the generic absoluteness phenomena of the Chang-plus model reduce to generic reinterpretation of universally Baire sets.
Such an approach does not work with the Chang-plus model over uB, since already Sealing for $L(\uB)$ deals with the sharp of $\uB$, which is beyond the universally Baire sets of reals.
Instead, to prove the main theorem we take inspiration from \cite{GS2026, GMS2026, Steel2023GappoSargsyan}, as well as important work regarding canonical determinacy models that properly extend $L(\uB)$, most importantly, \textcite{Trang2015Derived} and \textcite{MuellerSargsyan2025}.

\textcite{MuellerSargsyan2025} use $\omega_1$-sequences of consecutive Neeman genericity iterations to analyze generalized derived models.
In Section \ref{hom}, we recast their approach as a forcing notion.
This allows us to deal with $\omega$-sequences of ordinals as parameters by making use of the forcing theorem to predict how such parameters move through the relevant iterations.
It follows immediately from the analysis of this forcing presented in Section \ref{hom} that, in the $\Lev{\omega}{\lambda}$-extension for $\lambda$ a regular limit of Woodin cardinals above a supercompact cardinal, constructing the Chang model over uB does not produce sets of reals that are not universally Baire.
In Section \ref{chang}, we combine this lemma with results from \cite{Larson2004StationaryTower} and \cite{Poveda2026UltimateL} to show that Weak Sealing for the Chang model over uB holds, assuming two supercompact cardinals and a proper class of Woodin cardinals.
Section \ref{chang-plus} concerns the main theorem about the Chang-plus model over uB.
The section follows a similar heuristic as Section \ref{chang}.
We first obtain auxiliary lemmas for a Chang-derived model with supercompact measures derived from a normal $V$-measure.
Then, we relate this generalized derived model to the Chang-plus model over uB using a construction from Woodin's proof of $\Sigma^2_1$-absoluteness conditioned on $\mathsf{CH}$ (see \cite{Larson2004StationaryTower}).
In the end, we again tie everything together using results from \cite{Larson2004StationaryTower} and \cite{Poveda2026UltimateL}.

\section{Preliminaries on Extenders}

We will use the standard theory of derived extenders and extender ultrapowers, including long extenders (see e.g.\ Section 10.3 of \cite{Schindler2014}).
We state the relevant theorems and specify our terminology below.

\begin{definition}\label{derived-extender-def}
    Suppose $M,N$ are transitive models of $\ZFC^-$ and $i : M \to N$ is an elementary embedding.
    \begin{enumerate}[1.]
        \item For $\lambda \leq \Ord \cap N$, the $\lambda$-extender derived from $i$ is
            \[
            \{(A,i(A) \cap \lambda) \mid A \in \wp(\lambda) \cap M\}~.
            \]
        \item Let $E$ be the $\lambda$-extender derived from $i : M \to N$.
        Then, the ultrapower of $M$ by $E$, $\Ult(M,E)$, is the transitive collapse of
            \[
            \{i(f)(a) \mid f \in M, a \in [\lambda]^{<\omega}\}~.
            \]
        Letting $c$ be the corresponding collapse map, the ultrapower embedding of $(M,E)$ is 
            \[
            i^M_E = c \circ i : M \to \Ult(M,E)
            \]
        and we write $[a,f]$ for $c(i(f)(a))$.
    \end{enumerate}
\end{definition}             

\begin{lemma}\label{derived-extender-lemma}
    Suppose $E$ is the $\lambda$-extender derived from $i : M \to N$.
    \begin{enumerate}
        \item \L{}o\'s' theorem holds for $\Ult(M,E)$, i.e.
            \[
            \Ult(M,E) \models \varphi([a,f]) \iff a \in i\big(\{z \mid M \models \varphi(f(z))\}\big)~.
            \]
        \item Definition \ref{derived-extender-def}.2 does not depend on the choice of $i$, but only on the choice of $M$ and $E$.
        \item $k^i_E : [a,f] \mapsto i(f)(a)$ is an elementary embedding from $\Ult(M,E)$ to $N$.
        We have $i = k^i_E \circ i^M_E$ and $k^i_E$ is the identity below $\lambda$.
        Hence, $E$ is the $\lambda$-extender derived from $i^M_E$.
        \item If $\range(i)$ is $\in$-cofinal in $N$ and $\lambda = \Ord \cap N$, we have $\Ult(M,E) = N$ and $i^M_E = i$.
        Hence, $i : M \to N$ is an ultrapower embedding if and only if $\range(i)$ is $\in$-cofinal in $N$.
    \end{enumerate}
\end{lemma}

If $i : M \to N$ is such that $\range(i)$ is $\in$-cofinal in $N$, we say that $i : M \to N$ is cofinal.

\begin{definition}
    Suppose $i : M \to N$ is a cofinal elementary embedding between two transitive models of $\ZFC^-$.
    \begin{enumerate}
        \item We define the support of $i$ by
            \[
            \sprt(i) = \min\{\lambda \mid i = i^M_E \text{ where $E$ is the $\lambda$-extender derived from $i$}\}~.
            \]
        \item For $\lambda = \sprt(i)$ and $E$ the $\lambda$-extender derived from $i$, we call $E$ the faithful extender of $i$. 
    \end{enumerate}
\end{definition}

\begin{remark}
    \leavevmode
    \begin{enumerate}
        \item If $i$ is not the identity function, we have $\sprt(i)>\crit(i)$. 
        \item $\sprt(i) = \min\{\lambda \mid k_E^i = \id_N \text{ where $E$ is the $\lambda$-extender derived from $i$}\}$
    \end{enumerate}
\end{remark}

\begin{lemma}\label{basic-lifting-lemma}
    Suppose $M,N$ are transitive models of $\ZFC^-$ and $M^- = (H_\theta)^M$ for some $M$-regular ordinal $\theta$ such that $M^- \in M$.
    Given a cofinal elementary embedding $i : M^- \to N$, there is an elementary embedding $i^+ : M \to N^+$ extending $i$ with $i^+(M^-) = N$ and $\sprt(i^+) = \sprt(i)$.\footnote{The model $N^+$ is not necessarily well-founded. The definition of $\sprt(i^+)$ makes sense, even if $N^+$ is not well-founded.}
\end{lemma}

\begin{remark}
    Let $E$ be the faithful extender of $i : M^- \to N$.
    Then, we usually call $N^+$ as above the ultrapower of $M$ by $E$, and $i^+ : M \to N^+$ the associated ultrapower embedding.
    To save ink, we say that $i^+ : M \to N^+$ is the ultrapower of $M$ by $i$.
\end{remark}

\begin{lemma}
    Suppose $j : M  \to N$ is an elementary embedding between transitive models of $\ZFC^-$ and $\theta$ is regular in $M$.
    Let $M^- = (H_\theta)^M$ and suppose that there are elementary embeddings $\pi : M^- \to P$ and $\sigma : P \to j(M^-)$ with $\range (\pi)$ cofinal in $P$, and such that $j \rest M^- = \sigma \circ \pi$.
    Letting $\pi^+ : M \to P^+$ be the ultrapower of $M$ by $\pi$, 
        \[
        \sigma^+([a,f]) = j(f)(\sigma(a))
        \]
    defines an elementary embedding from $P^+$ to $N$ such that
        \[
        \sigma^+ \supseteq \sigma ~ \text{ and } ~ \sigma^+ \circ \pi^+ = j~.
        \]
\end{lemma}

\begin{lemma}\label{support-of-composition}
    Suppose $i : M \to N$ and $j : N \to P$ are cofinal elementary embeddings with $M,N,P$ transitive models of $\ZFC^-$.
    Suppose $j$ is not the identity and $\crit(j) \geq \sprt(i)$.
    Let $\lambda = \sprt(i)$ and let $E_0$ be the $\lambda$-extender derived from $i$.
    Let $\eta \geq \lambda$, let $E_1$ be the $\eta$-extender derived from $j$, and let $F$ be the $\eta$-extender derived from $j \circ i$.
    Then,
    \begin{enumerate}
        \item $E_0$ is the $\lambda$-extender derived from $j \circ i$,
        \item $\Ult(N,E_1) = \Ult(M,F)$, and
        \item $\sprt(j \circ i) = \sprt(j)$.
    \end{enumerate}
\end{lemma}


\begin{lemma}\label{direct-limit-support}
    Suppose $\langle i_n : M_n \to M_{n+1} \mid n < \omega \rangle$ is a sequence of cofinal elementary embeddings with each $M_n$ transitive, $M_n \models \ZFC^-$, and such that $\sprt(i_n) \leq \crit(i_{n+1})$.
    Let $M_{\infty}$ be the direct limit with direct limit maps $\langle i_{n,\infty} : M_n \to M_{\infty} \mid n < \omega \rangle$, and assume that $M_{\infty}$ is well-founded.
    Then, for all $n$, we have
        \[
        \sprt(i_{n,\infty}) = \sup_{n<\omega} \sprt(i_n)~.
        \]
\end{lemma}

\section{A characterization of Hom*}\label{hom}

At the center of this section is a forcing notion that abstracts relevant properties of consecutive Neeman genericity iterations with realizations and without overlap in the branch extenders.
The conditions of the forcing can be thought of as sequences of such consecutive genericity iterations, although what constitutes a condition in the forcing is a more general notion.
The construction is based on the analysis in Section 10 of \cite{MuellerSargsyan2025}, where they consider $\omega_1$-sequences of consecutive Neeman genericity iterations for a similar purpose, i.e.\ for the analysis of generalized derived models.
However, the sequences there are not taken to be generic.
This is the key distinction to our approach here.
By recasting the analysis of \cite{MuellerSargsyan2025} as a forcing notion and considering its generics, we can use the Forcing Theorem to predict how parameters are mapped along the tail embeddings of the iterations.
This allows us to deal with $\omega$-sequences of ordinals as parameters, which neither have canonical representations (unlike members of $\Hom^*$), nor can they be circumvented by considering ``a least counterexample'' (unlike ordinal parameters).
It is this predictability for definitions of sets of reals that lets us invoke the Windszus Lemma (see Lemma 1.1 of \cite{Steel2007}) to extract homogeneously Suslin representations. 
This is the content of Part 2 and Part 3 of Lemma \ref{res-lemma1} below.
Part 1 of the same lemma, justifies the application to the Chang model over uB.

Given two elementary embeddings $\sigma : P \to N$ and $\tau : Q \to N$ such that $\range\sigma \subseteq \range\tau$, we write $i_{\sigma,\tau} = \tau^{-1} \circ \sigma$.

\begin{definition}
    Suppose $j : M \to N$ is a cofinal elementary embedding between transitive models of $\ZFC$.
    Let $A(j)$ be the set of all elementary embeddings $\sigma : P \to N$ with $P$ transitive, $\range(j) \subseteq \range(\sigma)$, and such that $\sprt(i_{j,\sigma}) < M \cap \Ord$. The forcing $\mathbb{A}(j)$ has the elements of $A(j)$ as conditions with the partial ordering given by
            \[
            \sigma > \tau \iff \range \sigma \subsetneq \range \tau ~\wedge ~ \crit(i_{\sigma,\tau}) \geq \sprt(i_{j,\sigma}) .
            \]
\end{definition}

\begin{remark}
    By Lemma \ref{support-of-composition}, the order defined above is transitive, it has no infinite increasing chains, and if any two conditions are compatible, then one of them is an extension of the other, i.e. the order of $\mathbb{A}(j)$ is a tree with root $j$.
    If $M \cap \Ord$ has uncountable cofinality, the forcing $\mathbb{A}(j)$ is countably closed, by Lemma \ref{direct-limit-support}.
\end{remark}

For $j: M \to N$ as above and $\sigma \in \mathbb{A}(j)$, we write $i_{\sigma} = \sigma^{-1} \circ j$.
Given a subset $h \subseteq \mathbb{A}(j)$, we let $P_h$ be the transitive collapse of $\bigcup \{\range(\sigma) \mid \sigma \in h \}$ with uncollapse map $\sigma_h : P_h \to N$.
We write $i_h = \sigma_h^{-1} \circ j$ and $i_{\tau,h} = \sigma_h^{-1} \circ \tau$ for $\tau \in h$.
If $h$ is downwards directed (or equivalently, $h$ is a decreasing chain), $\sigma_h$, $i_h$ and $i_{\tau,h}$ are cofinal elementary embeddings.
This still works, if $h$ is in a generic extension of $V$.
Say that $h$ is tame if, for each $\sigma \in h$ and every ordinal $\alpha \in \dom(\sigma)$, there is some $\tau \leq \sigma$ in $h$ such that $i_{\sigma,h}(\alpha) = i_{\sigma,\tau}(\alpha)$.

\begin{lemma}
    Suppose $j : M \to N$ is a cofinal elementary embedding between transitive models of $\ZFC$.
    Further suppose that $M \subseteq H_{\omega_1}$.
    Given a tame chain $h \subseteq \mathbb{A}(j)$ in some forcing extension of $V$, every ordinal in $P_h$ is countable in $V$.
    In particular,
        \[
        V[h] \models P_h \subseteq H_{\omega_1}~.
        \]
\end{lemma}

\begin{proof}
    Take any $x \in P_h$.
    Find $\sigma : P \to N$ in $h$ and $y \in P$ such that $x = i_{\sigma,h}(y)$.
    Let $\alpha$ be the $P$-cardinality of $y$.
    By tameness, there is $\tau \leq \sigma$ in $h$ so that $i_{\sigma,h}(\alpha) = i_{\sigma,\tau}(\alpha)$.
    Assume without loss of generality $\tau = \sigma$.
    Find $\beta \in M$ such that $i_{j,\sigma}(\beta) > \alpha$.
    Now, it suffices to show that $i_{j,\sigma}(\beta)$ is countable in $V[h]$.
    Letting $\lambda = \sprt(i_{j,\sigma})$, we compute 
        \[
        |i_{j,\sigma}(\beta)| \leq |\{(a,f) \mid f : [\lambda]^{|a|} \to \beta , ~ f \in M , ~ a \in [\lambda]^{<\omega}\}| \leq |(\beta^\lambda)^M| = \aleph_0
        \]
\end{proof}

\begin{remark}
    It is easy to see that, if $M$ has unboundedly many measurables, every $\mathbb{A}(j)$-generic over $V$ is tame.
\end{remark}

The following lemma is central to our analysis of Chang models over $\uB$.

\begin{lemma}\label{res-lemma1}
    Suppose $\kappa<\lambda$ are cardinals, $\lambda$ is a regular limit of Woodin cardinals, and $j : V \to M$ is a $\lambda$-supercompactness embedding with $\crit(j)=\kappa$.
    \begin{itemize}
        \item Let $g$ be $\Lev{\omega}{\lambda}$ generic over $V$.
        \item Let $\mathbb{P}$ be $\mathbb{A}(j\rest V_{\lambda})$ computed in $V[g]$, and let $h$ be a $\mathbb{P}$-generic over $V[g]$.
        \item Let $i_h^+ : V \to P_h^+$ be the ultrapower of $V$ by $i_h : V_\lambda \to P_h$.
    \end{itemize}
    Then, all of the following hold:
    \begin{enumerate}[1.]
        \item Each $x \in \R_g$ is in some set generic extension of $P_h$.
        Thus, in some forcing extension of $V[g][h]$, there is a $\Lev{\omega}{\lambda}$-generic $g'$ over $P_h^+$ with 
            \[
            \R^{P_h^+[g']} = \R_g ~ ,
            \]
        and thus
            \[
            (\Hom^*)^{P_h^+[g']} = \Hom^*_g ~ \text{ and } ~  (\alpha^{\omega})^{P_h^+[g']} = (\alpha^{\omega})^{V[g]}
            \]
        where $\alpha = (\lambda^+)^{P_h^+} = (\omega_2)^{P_h^+[g']}$.
        \item Suppose $g'$ is as above.
        Then, in $V[g]$, for each $\sigma \in \mathbb{P}$, there is a set $A \subseteq \mathbb{P}$ and some $\xi < \lambda$ such that
        \begin{enumerate}[(a)]
            \item $\tau \leq \sigma$ for each $\tau \in A$,
            \item $\sprt(i_{\sigma,\tau}) < i_{\sigma,\tau}(\xi)$ for all $\tau \in A$,
            \item for each $x \in \R_g$, there is some $\tau : Q \to N$ in $A$ such that $x$ is generic over $Q$ for a forcing of rank less than $i_{\sigma,\tau}(\xi)$, and
            \item $\{E_{\sigma,\tau} \mid \tau \in A,~ E_{\sigma, \tau} \text{ is the faithful extender of } i_{\sigma,\tau} \}$ is coded as a member of $\Hom^*_g$.
        \end{enumerate}
        \item Let $g'$ be as above and set $Z = V[g] \cap P_h^+(\R_g)$.
        For every set of reals $B \in V[g]$, we have
            \[
            B \in \Hom^*_g \iff B \text{ is definable in $P_h^+[g']$ from some parameter in $Z$}~.
            \]
    \end{enumerate}
\end{lemma}

\begin{proof}
    1:  Note that, for each real $x$, the set of conditions $p
    \in \mathbb{P}$ so that $x$ is generic over $\dom(p)$ is dense.
    By forming an ultrapower of $\dom(p)$ above where $x$ is generic, we ensure that the according initial segment does not change when passing to further extensions.
    Hence, by genericity, each real of $V[g]$ is generic over $P_h$.
    Note that $\lambda = \omega_1^{V[g]}$.
    So, to obtain $g'$, one simply forces with countable initial segments as approximations (see Lemma 3.1.5 of \cite{Larson2004StationaryTower}; see also Remark \ref{forcing-to-add-generic} below).
    For such a $g'$, we have
        \[
        \R^{P_h^+[g']} = \R_g ~.
        \]
    To see that this implies
        \[
        (\Hom^*)^{P_h^+[g']} = \Hom_g^* ~,
        \]
    one uses that $\lambda$ is a limit of Woodin cardinals, which yield the existence of flipping functions (see Lemma 10.1 of \cite{MuellerSargsyan2025}; see also \cite{Steel2007}).
    To see that
        \[
        (\alpha^\omega)^{P_h^+[g']} = (\alpha^\omega)^{V[g]} ~,
        \]
    where $\alpha = (\lambda^+)^{P_h^+}$, first note that $\lambda$-cc of the Levy collapse in $P_h^+$ together with the countable closure of $\mathbb{P}$ give
        \[
        (\Ord^{\omega})^{P_h^+[g']} \subseteq (\Ord^{\omega})^{P_h^+(\R_g)} \subseteq (\Ord^\omega)^{V[g]} ~.
        \]
    To see the remaining inclusion, fix $s \in (\alpha^\omega)^{V[g]}$ and let $\beta$ be the strict supremum of $s$.
    Note that $\beta$ is below $\alpha = (\lambda^+)^{P_h^+} = i_h^+((\lambda^+)^V)$ since $i_h^+$ is continuous at $(\lambda^+)^V$.
    Fix an injection $f : \beta \to \lambda$ in $P_h^+$.
    Then, $f[s]$ is in $V[g]$ and thus coded as a member of $\R_g$.
    Hence, $s \in P_h^+(\R_g) \subseteq P_h^+[g']$.
    This concludes the proof of Part 1.
    
    2: This is essentially just an application of the Windszus Lemma together with existence of realizable Neeman genericity iterations (see the proof of Theorem 10.4 of \cite{MuellerSargsyan2025}; see also \cite{Steel2007}).
    To obtain the desired set of codes for extenders, we compute the branch extender, for each iteration tree in the set produced by the Windszus Lemma.
    Since $\Hom^*_g$ is projectively closed, the resulting set of reals is still in $\Hom^*_g$.

    3: The implication from left to right is clear, since $\Hom^*_g \subseteq Z$.
    It remains to prove that each set of reals $B \in V[g]$ that is definable in $P_h^+[g']$ from some parameter in $Z$ is in $\Hom^*_g$.
    We claim that Part 2, yields $A' \in \Hom^*_g$ such that $B$ is projective in $A'$ (cf. Theorem 10.4 of \cite{MuellerSargsyan2025}; see also \cite{Steel2007}).
    Let us explain how to see this.
    Let $z \in Z$ be such that $B$ is definable from $z$ via some $\in$-formula $\varphi$ in $P_h^+[g']$, i.e.
        \[
        x \in B \iff P_h^+[g'] \models \varphi(x,z)~.
        \]
    Let $r \in \R_g$ and $b \in P_h^+$ be such that, for some $\in$-term $t$, we have
        \[
        P_h^+[g'] \models t(r,b) = z~.
        \]
    By homogeneity of the Levy collapse, we have
        \[
        x \in B \iff P_h^+[r][x] \models ~ \forces_{\Lev{\omega}{\lambda}} \varphi( x, t( r, b) ) ~.
        \]
    Fix $\tau \in h$ such that $b \in \range(i^+_{\tau,h})$ and let $b'$ be such that $i^+_{\tau,h}(b') = b$.
    By strengthening the condition $\tau$, we may assume that $r$ is generic over $\dom(\tau)$ below $\sprt(i_\tau)$ and that $\tau$ forces
        \[
        x \in B \iff P_h^+[r][x] \models ~ \forces_{\Lev{\omega}{\lambda}} \varphi( x, t( r, i^+_{\tau,h}(b')) ) ~.
        \]
    We apply Part 2 to this $\tau$, obtaining $A$, and we let $A' \in \Hom^*_g$ be the associated coded set of faithful extenders.
    Now, there is some $\xi < \lambda$ so that, for each $x \in \R_g$, we find $\tau' \leq \tau$ in $A$ with $x$ generic over $\dom(\tau')$ below $i_{\tau,\tau'}(\xi)$.
    Let $P = \dom(\tau)$ and let $i_\tau^+ : V \to P^+$ be the ultrapower of $V$ by $i_\tau : V_\lambda \to P$.
    We define a $\Lev{\omega}{\xi}$-name $\dot C$ in $P^+[r]$ by
        \begin{align*}
            (p,\dot x) \in \dot{C} \iff P^+[r] \models ~
            & \text{$\dot x$ is a canonical name for a real} ~ \wedge \\
            & p \forces_{\Lev{\omega}{\xi}} (\forces_{\Lev{\omega}{\lambda}} \varphi(\dot x, t(r,b')))
        \end{align*}
    Fix a $P$-inaccessible $\xi' \in (\xi,\lambda)$ and let $P_{\xi'}$ denote the set of members of $P$ that have rank less than $\xi'$.
    Notice that $\dot C \in P_{\xi'} [r]$.
    To check whether $x \in \R_g$ makes it into $B$, we consider all extenders $E$ coded by members of $A'$, and letting $i_E : P_{\xi'} [r] \to Q$ be the ultrapower, we test whether
        \[
        \forall k ~ \Lev{\omega}{i_E(\xi)}\text{-generic over } Q ~\big( x \in Q[k] \Rightarrow x \in i_E(\dot C)^k \big)
        \]
    Since $P_{\xi'} [r]$ is coded as a real in $V[g]$, this definition shows that $B$ is projective in $A'$, and thus we have $B \in \Hom^*_g$.\footnote{To see that the claimed definition of $B$ works, let $\tau' \in A$ be such that $E = E_{\tau,\tau'}$ and take a $\mathbb{P}$-generic $h$ over $V[g]$ such that $\tau' \in h$ and such that $\crit(i_{\tau',h})$ is sufficiently high.
    Then, note that the definition of $\dot C$ in $P^+[r]$ translates to the required property of $i_{\tau,h}(\dot C)$ in $P_h^+[r]$.}
\end{proof}

\begin{remark}\label{forcing-to-add-generic}
    In Part 1 of Lemma \ref{res-lemma1}, the natural forcing in $V[g][h]$ to add $g'$ consists of conditions $q$ such that, for some $\alpha < \lambda$, $q$ is a $\Lev{\omega}{\alpha}$-generic over $P^+_h$, and the order is given by end extension (see Lemma 3.1.5 of \cite{Larson2004StationaryTower}).
    A straightforward master condition argument shows that this forcing is totally proper, i.e.\ proper and $\omega$-distributive (\cite[Proposition~3.3]{EisworthRoitman1999}).
\end{remark}

The following is standard (see e.g.\ Section 3.4 of \cite{Larson2004StationaryTower}).

\begin{fact}\label{hom-is-ub}
    If there is a proper class of Woodin cardinals, $\kappa$ is supercompact, $\lambda$ is a regular limit of Woodin cardinals above $\kappa$, and $g$ is $\Lev{\omega}{\lambda}$-generic over $V$, we have
        \[
        \Hom^*_g = \uB^{V[g]}
        \]
\end{fact}

\section{Chang over uB}\label{chang}

\begin{definition}\label{chang-def}
    The \emph{Chang model over uB} is 
        \[
        \CuB = L(\uB,\Ord^{\omega}) ~.
        \]
    The language of the Chang model over uB is
        \[
        \mathcal{L}_{\uB} = \{\dot \in\} \cup \{\dot A \mid A \in \uB\}~.
        \]
    We view $\CuB$ as an $\mathcal{L}_{\uB}$-model with the obvious interpretations.
\end{definition}

Given a $V$-generic $g$ we write $\R_g = \R^{V[g]}$, $\uB_g = \uB^{V[g]}$ and $\CuB^g = (\CuB)^{V[g]}$
We call two generics $g,h$ consecutive if $g$ is generic over $V$ and $h$ is generic over $V[g]$.

\begin{definition}
    \emph{Weak Sealing for Chang over uB} asserts that for every pair of consecutive generics $g,h$ the following hold:
    \begin{enumerate}[(i)]
        \item $\CuB^g \cap \wp(\R_g) = \uB_g$, and
        \item $\CuB^g$ and $\CuB^{g*h}$ are elementarily equivalent in the language of $\CuB^g$.\footnote{For $A \in \uB_g$, the associated symbol $\dot A$ is interpreted in $\CuB^{g*h}$ as $A_h$, the canonical reinterpretation of $A$ in $V[g*h]$.}
    \end{enumerate}
\end{definition}

\begin{theorem}\label{chang-over-ub-thm}
    Suppose there are a proper class of Woodin cardinals and two supercompact cardinals.
    Then, Weak Sealing for Chang over uB holds.
\end{theorem}

\begin{corollary}
    Suppose there are a proper class of Woodin cardinals and two supercompact cardinals.
    Given any generic $g$ over $V$, we have
        \[
        \CuB^g \models \AD^+~.
        \]
\end{corollary}

The following is the key lemma of this section.

\begin{lemma}\label{main-chang-lemma}
    Suppose there is a proper class of Woodin cardinals and $\kappa < \lambda$ are cardinals such that $\kappa$ is supercompact and $\lambda$ is a regular limit of Woodin cardinals.
    Then,
        \[
        V^{\Col{\omega}{<\lambda}} \models \wp(\R)^{\mathcal{C}_{\uB}} = \uB ~.
        \]
\end{lemma}

\begin{proof}
    We work in the $\Lev{\omega}{\lambda}$ extension of $V$.
    Note that $|\uB| = \aleph_1$, and hence a straightforward condensation argument shows that all sets of reals of $\CuB$ appear below $\omega_2$, i.e.\ for each $A \in \wp(\R) \cap \CuB$ there is $\alpha < \omega_2$ such that $A$ appears in $L_\alpha(\uB,\alpha^\omega)$.
    But any such $A$ is $\uB$, by Lemma \ref{res-lemma1} together with Fact~\ref{hom-is-ub}.
\end{proof}

We say that $\delta$ is \emph{good for the countable tower}, if for any $\mathbb{Q}_{<\delta}$-generic $g$ over $V$, with $j : V \to M$ the associated generic embedding, we have $\uB^M = \uB_g$.
Here $\mathbb{Q}_{<\delta}$ is the countable tower forcing below $\delta$ of \cite{Larson2004StationaryTower}.
Assuming a proper class of Woodin cardinals, \textcite{Poveda2026UltimateL} shows that $\delta$ is good for the countable tower whenever $\delta$ is supercompact.

\begin{lemma}\label{st-chang-lemma}
    Suppose there is a proper class of Woodin cardinals and $\kappa < \delta$ are cardinals such that $\kappa$ is supercompact and $\delta$ is a Woodin cardinal that is a limit of Woodin cardinals and good for the countable tower.
    Then,
        \[
        \CuB \cap \wp(\R) = \uB~.
        \]
    and, if $g$ is generic for a forcing of size ${<}\delta$ such that $\delta$ is still good for the countable tower in $V[g]$,
        \[
        \CuB \equiv_{\mathcal{L}_\uB} \CuB^g~.
        \]
\end{lemma}

\begin{proof}
    Note that Lemma \ref{main-chang-lemma} applies to the Levy collapse at $\delta$.
    The theorem then follows from Theorem 3.1.6 of \cite{Larson2004StationaryTower} together with Theorem 3.4.5 of the same reference.
\end{proof}

\begin{proof}[Proof sketch for Theorem \ref{chang-over-ub-thm}]
Argue as in the proof of Lemma \ref{st-chang-lemma} working inside the relevant forcing extensions of a sufficiently supercompact ultrapower $j : V \to M$ with critical point the second supercompact. 
By \cite{Poveda2026UltimateL}, $j(\crit(j))$ is good for the countable tower in the relevant forcing extensions of $M$.
\end{proof}

\section{Chang-plus over uB}\label{chang-plus}

\begin{definition}\label{chang-plus-def}
    The \textit{Chang-plus model over uB} is 
        \[
        \CuB^+ = L(\uB,\Ord^{\omega})[\langle \mu_{\alpha} \mid \alpha \in \Ord \rangle]
        \]
    where $\mu_{\alpha}$ is the filter generated by the club subsets of $\wp_{\omega_1}(\alpha^{\omega})$.
    We also write
        \[
        \CuB^+ | \gamma = L_\gamma(\uB,({<}\gamma)^{\omega})[\langle \mu_{\alpha} \mid \alpha \in \gamma \rangle] ~,
        \]
    where $({<}\gamma)^\omega$ denotes the set of bounded $\omega$ sequences in $\gamma$.
\end{definition}

As we did for the Chang model over uB, we view the Chang-plus model over uB as an $\mathcal{L}_\uB$-model with natural interpretations.
We say that ``$\CuB^+$ exists'' if, for each ordinal $\alpha$, the restriction $\mu_\alpha \cap \CuB^+$ is an ultrafilter.

\begin{definition}\label{chang-plus-weak-sealing-def}
    \emph{Weak Sealing for Chang-plus over uB} asserts that $\CuB^+$ exists in every forcing extension of $V$ and for every pair of consecutive generics $g,h$ the following hold:
    \begin{enumerate}[(i)]
        \item $(\CuB^+)^{V[g]} \cap \wp(\R_g) = \uB_g$, and
        \item $(\CuB^+)^{V[g]} \equiv_\mathcal{L} (\CuB^+)^{V[g*h]}$ where $\mathcal{L} = \{\dot \in\} \cup \{\dot A \mid A \in \uB_g\}$.
    \end{enumerate}
\end{definition}

The main theorem of this section is the following.

\begin{theorem}\label{chang-plus-weak-sealing-thm}
    Suppose there are a proper class of Woodin cardinals and two supercompact cardinals.
    Then, Weak Sealing for Chang-plus over uB holds.
\end{theorem}

We consider an auxiliary construction, the Chang-plus-derived model.
Variants of this construction appear in \cite{Trang2015Structure, Trang2015Derived, Steel2023GappoSargsyan, GMS2026, MuellerSargsyan2025}.
Lemma \ref{sc-measures-lemma} is a minor generalization of what appears essentially already in \cite{Trang2015Derived}.
It also appears without proof in \cite{Steel2023GappoSargsyan}.
Lemma \ref{res-lemma2} appears almost in \cite{Steel2023GappoSargsyan}, although we will be a little bit more careful, since in our context the relevant iterate and its Levy collapse generic exist only in a forcing extension.

\begin{definition}\label{cdm-def}
    Suppose $\lambda$ is a measurable cardinal that is a limit of Woodin cardinals and let $\xi = \lambda^+$.
    \begin{itemize}
        \item Let $U$ be a normal $\lambda$-complete measure on $\lambda$ with associated ultrapower embedding $i : V \to M$.
        \item Fix a $\Col{\omega}{<\lambda}$-generic $g$ over $V$ and let $i^+ : V[g] \to M[g']$ be a lift of $i$.
    \end{itemize}
    The \textit{Chang-plus derived model of $(U,g)$} is
        \[
        \CDM^+(U,g) = L(\Hom^*_g,\xi^{\omega})[\langle U_{\alpha} \mid \alpha < \xi \rangle].
        \]
    where $\xi^{\omega}$ is computed in $V[g]$ and, setting $Z_{\alpha} = (\alpha^{\omega})^{V[g]}$, the filter $U_{\alpha}$ is given by
        \[
        A \in U_{\alpha} \iff i^+[Z_{\alpha}] \in i^+(A).
        \]
    For $\gamma \leq \xi$, we also write
        \[
        \CDM^+(U,g) | \gamma = L_{\gamma}(\Hom^*_g,({<}\gamma)^{\omega})[\langle U_{\alpha} \mid \alpha < \gamma \rangle]
        \]
    where $({<}\gamma)^{\omega} = \bigcup_{\beta < \gamma} \beta^{\omega}$.
\end{definition}

\begin{remark}
    We will see that the definition of $\CDM^+(U,g)$ does not depend on the choice of $g'$.
\end{remark}

\begin{lemma}\label{sc-measures-lemma}
    Suppose $\lambda$, $g$, $U_{\alpha}$ and $Z_{\alpha}$ are as in Definition \ref{cdm-def}.
    For $\alpha \in [2,\lambda^+)$, setting $U_{\alpha}' = U_{\alpha} \cap V(\R_g)$, we have
        \[
        V(\R_g) \models U_{\alpha}' \text{ is a normal fine measure on } \wp_{\omega_1}(Z_{\alpha}) ~.
        \]
\end{lemma}

\begin{proof}
    We first consider the case $\alpha = 2$.
    Then, in $V[g]$, we have
        \[
        U_2 = \{A \subseteq \wp_{\omega_1}(\R_g) \mid \R_g \in i^+(A)\}~.
        \]
    Now, fix some $A \subseteq \wp_{\omega_1}(\R_g)$ in $V(\R_g)$, as well as an $\in$-formula $\varphi$, some $x \in V$ and a $y \in \R_g$ such that
        \[
        s \in A \iff V[g] \models \varphi(s,x,y) ~.
        \]
    Thus, in $M[g']$, the image $i^+(A)$ is defined by the formula $\varphi(s,i(x),y)$.
    We have
        \[
        A \in U_2 \iff \R_g \in i^+(A) \iff M[g] \models \emptyset \forces_{\Col{\omega}{<i(\lambda)}} \varphi(\R_g,i(x),y) ~.
        \]
    Noting that $\R_g$ is definable without parameters in $M[g]$, we convert the right hand side above to an $\in$-formula $\psi$ such that
        \[
        A \in U_2 \iff M[y] \models \psi(\lambda,i(\lambda),i(x),y)~.
        \]
    By \L{}o\'s' theorem, we have
        \[
        A \in U_2 \iff \{\kappa < \lambda \mid  V[y] \models \psi(\kappa,\lambda,x,y)\} \in U_y ~,
        \]
    where $U_y$ is the measure generated by $U$ in $V[y]$.
    By homogeneity of the Levy collapse, we also have
        \[
         (\wp_{\omega_1}(\R_g) \setminus A) \in U_2 \iff M[y] \models \neg \psi(\lambda,i(\lambda),i(x),y) ~.
        \]
    It follows that $U_2 \cap V(\R_g)$ is a countably complete ultrafilter in $V(\R_g)$.
    Fineness of $U_2$ is immediate from the definition.
    Next we show that $U_2 \cap V(\R_g)$ is normal in $V(\R_g)$.
    We do so by showing closure under diagonal intersections.
    Fix $\vec X = \langle X_z \mid z \in \R_g \rangle$ in $V(\R_g)$ such that each $X_z$ is in $U_2$, and let
        \[
        Y = \Delta \vec X = \{ \sigma \in \wp_{\omega_1}(\R_g) \mid \forall z \in \sigma : \sigma \in X_z\}~.
        \]
    Then, 
        \[
        Y \in U_2 \iff \R_g \in \Delta i^+(\vec X) \iff \forall z \in \R_g : \R_g \in i^+(\vec X)(z) ~.
        \]
    But for $z \in \R_g$, we have $i^+(z) = z$, and thus, the right hand side just says that $\R_g$ is in the intersection of $\langle i^+(X_z) \mid z \in \R_g \rangle$, which is true by assumption.
    This concludes the case $\alpha = 2$.

    For a surjection $f : \R_g \to Z_\alpha$, let $\bar f : \wp_{\omega_1}(\R_g) \to \wp_{\omega_1}(Z_\alpha)$ be the surjection induced by $f$, i.e. $\bar f$ is given by $\bar f(\sigma) = f[\sigma]$.
    To finish the proof of Lemma \ref{sc-measures-lemma} one readily checks that, for each $\alpha \in (2,\lambda^+)$ and any surjection $f : \R_g \to Z_\alpha$ in $V[g]$, we have
        \[
        U_\alpha = \{A \mid \bar f^{-1}[A] \in U_2\}~,
        \]
    and hence, if $f \in V(\R_g)$,
        \[
        U_\alpha' = \{ A \mid \bar f^{-1} [A] \in U_2'\}~.
        \]
\end{proof}

The following is a consequence from the above proof.

\begin{fact}\label{obv-fact}
    Suppose $\lambda,g,U,U_2$ are as above.
    For $A \in V(\R_g)$, we have
        \[
        A \in U_2 \iff \exists X \in U : X \subseteq \{\kappa < \lambda \mid s_\kappa \in A\}~,
        \]
    where $s_\kappa = 2^{\omega} \cap V[g \rest \kappa]$.
\end{fact}

Our goal is to prove an analogue of Lemma \ref{main-chang-lemma}.
To this end, we extend Lemma \ref{res-lemma1}.

\begin{lemma}\label{res-lemma2}
    Suppose $\kappa,\lambda,j,g,\mathbb{P},h$ are as in Lemma \ref{res-lemma1}, and let again $i_h^+ : V \to P_h^+$ be the ultrapower of $V$ by $i_h$.
    \begin{itemize}
        \item Suppose further that $\lambda$ is measurable and $U$ is a normal measure on $\lambda$.
        \item Let $g'$ be a $\Lev{\omega}{\lambda}$-generic over $P_h^+$ in some totally proper extension of $V[g][h]$ such that $\R^{P_h^+[g']} = \R_g$.
        \item For $\alpha < \lambda^+$, let $U_\alpha$ be as in Definition \ref{cdm-def}, and let $W_\alpha$ be given by the same definition computed in $P_h^+[g']$, using $i_h^+(U)$ instead of $U$.
    \end{itemize}
    Then, $U_{\alpha}$ and $W_{\alpha}$ agree on all members of $V(\R_g) \cap P_h^+(\R_g)$.
\end{lemma}

\begin{proof}
    Let $\theta$ be sufficiently large, let $\mathcal{H} = (H_\theta[g], \in , H_\theta, U, g , \mathbb{P})$, and let $\mathcal{X} \prec \mathcal{H}$ be countably closed and of size $\aleph_1$ in $V[g]$.
    The structure $\mathcal{X}$ has a universe $X[g]$ for some $X \prec H_\theta$.
    We let $M[g]$ be the transitive collapse of $X[g]$ with collapse map $\pi : X[g] \to M[g]$.
    Note that $\pi(V_\lambda) = (V_{\lambda})^M = V_{\lambda}$ and $\pi(U) \subseteq U$.
    Construct a continuous descending sequence $\langle \sigma_\alpha \mid \alpha < \lambda \rangle$ in $\pi(\mathbb{P})$ such that 
        \[
        h = \{\tau \in \pi(\mathbb{P}) \mid \exists \alpha < \lambda : \sigma_\alpha \leq \tau \}
        \]
    is generic over $M[g]$ and such that $\crit(\sigma_{\alpha+1}^{-1} \circ \sigma_\alpha) > \alpha$ for all $\alpha < \lambda$.
    Let $i_h : V_{\lambda} \to P_h$ be the generic embedding associated to $h$, let $i_h^+ : M \to P_h^+$ be the ultrapower of $M$ by $i_h$, and set $W = i_h^+(\pi(U))$
    We write $P_\alpha = \dom(\sigma_\alpha)$.
    For $\alpha \leq \beta \leq \lambda$, we let $i_{\alpha,\beta} = \sigma_\beta^{-1} \circ \sigma_\alpha$ if $\beta < \lambda$, and otherwise we let $i_{\alpha,\beta}$ be the direct limit map.
    Hence, $P_\lambda = P_h$ and $i_{0,\lambda} = i_h$.
    Setting $P_0^+ = M$, we take $i_{\alpha,\beta}^+ : P_\alpha^+ \to P_\beta^+$ to be the ultrapower of $P_\alpha^+$ by $i_{\alpha,\beta}$.
    (In particular, we have $P_\lambda^+ = P_h^+$ and $i_{0,\lambda}^+ = i_h^+$)
    A density argument shows that for each $\alpha < \lambda$ there is some $\beta < \lambda$ such that $i_{0,\beta}(\alpha) < \crit(i_{\beta,\beta+1})$.
    It follows that there are club many $\alpha$ with $i_{0,\alpha}[\alpha] \subseteq \alpha$.
    We first show the following claim:
    \begin{claim}\label{meas-claim1}
        $\Fix(i_h) = \{\kappa < \lambda \mid i_h(\kappa) = \kappa\}$ is $U$-measure-1.
    \end{claim}
    \begin{proof}[Proof of Claim \ref{meas-claim1}]
        To see this, notice that the $\lambda$-cc of $\Lev{\omega}{\lambda}$ implies that each $\Fix(i_{0,\alpha})$ is $U$-measure-1, that $U$ generates a normal filter in $V[g]$, and that the club filter on $\lambda$ in $V[g]$ is generated by the clubs of $V$.
        Letting $E$ be the club of $\alpha$ such that $i_{0,\alpha}[\alpha] \subseteq \alpha$, we have
            \[
            \Fix(i_h) \supseteq E \cap  \Delta_{\alpha < \lambda} \Fix(i_{0,\alpha}) ~.
            \]
        Hence, $\Fix(i_h)$, and in fact all $\Fix(i_{\alpha,\beta})$, are $U$-measure-1.
    \end{proof}
    Next, we have the following claim.
    \begin{claim}\label{meas-claim2}
        Every member of $W$ is $U$-measure-1.
    \end{claim}
    \begin{proof}[Proof of Claim \ref{meas-claim2}]
        Take any $A \in W$, let $A' \subseteq \lambda$ and $\alpha < \lambda$ be such that $i_{\alpha,\lambda}^+(A') = A$.
        We find a function $f \in M$ with $\dom(f)$ bounded in $\lambda$ and $\range(f) \subseteq U$, and such that $A' = i_{0,\alpha}^+(f)(a)$ for some $a \in [\lambda]^{<\omega}$.
        Notice that $\bigcap \range(f)$ is $U$-measure-1, by the $\lambda$-cc of the Levy collapse.
        Since $\Fix(i_h) \cap \bigcap \range(f)$ is a subset of $A'$, by \L{}o\'s, also $A'$ is $U$-measure-1.
        Then, $A$ is $U$-measure-1, since it includes the intersection $A' \cap \Fix(i_h)$.
    \end{proof}
    In a totally proper extension of $V[g]$, take a $\Lev{\omega}{\lambda}$-generic $g'$ over $P_h^+$ with $\R^{P_h^+[g']} = \R_g$.
    Let $W_\alpha$ be given by the same definition as $U_\alpha$ (Definition \ref{cdm-def}) but in $P_h^+[g']$ and using $W$ instead of $U$.
    The following claim essentially concludes the proof.
    \begin{claim}\label{meas-claim3}
        $W_\alpha \cap V(\R_g) \cap P_h^+(\R_g) \subseteq U_\alpha$ for all $\alpha < (\lambda^+)^M$.
    \end{claim}
    \begin{proof}[Proof of Claim \ref{meas-claim3}]
        Suppose towards contradiction there is some $A \in W_\alpha \cap P_h^+(\R_g) \cap V(\R_g)$ such that its complement is in $U_\alpha$.
        Take surjections $f : 2^{\omega} \to \alpha^\omega$ and $f' : 2^{\omega} \to \alpha^\omega$ with $f \in V(\R_g)$ and $f' \in P_h^+(\R_g)$.
        For $\kappa < \lambda$, let $s_\kappa = f [2^{\omega} \cap V[g \rest \kappa]]$ and $t_\kappa = f'[2^\omega \cap P_h^+[g' \rest \kappa]]$.
        By Fact \ref{obv-fact}, there is $Y \in U$ and $Z \in W$ such that 
            \[
            Y \subseteq \{\kappa \mid s_\kappa \notin A\} \text{ and } Z \subseteq \{\kappa \mid t_\kappa \in A\}~.
            \]
        Then, $Y \cap Z$ is $U$-measure-1.
        Let 
            \[
            S = Y \cap Z \cap \Fix(i_h) \cap \{\kappa \mid \kappa \text{ is inaccessible in } V\}
            \]
        and note that $S$ is still $U$-measure-1, and hence stationary in $V[g]$.
        By properness, $S$ is still stationary in $V[g][g']$.
        Now, consider in $V[g][g']$ the club
            \[
            C = \Big\{\kappa < \lambda \mid \bigcup_{\xi<\kappa} s_\xi = \bigcup_{\xi < \kappa} t_\xi \Big\}~.
            \]
        Note that any $\kappa \in S \cap C$ is such that $s_\kappa = t_\kappa$.
        But then, $s_\kappa$ is both in $A$ and not in $A$ - a contradiction.
    \end{proof}
    Since the elementary substructure $\mathcal{X} \prec \mathcal{H}$ and the generic $h$ at the beginning of the proof were (sufficiently) arbitrary, we are done.
\end{proof}

Using Lemma \ref{res-lemma2}, we can now argue as in the proof of Lemma \ref{main-chang-lemma} to get the following.

\begin{lemma}\label{main-chang-plus-lemma}
    Suppose there is a proper class of Woodin cardinals, $\kappa$ is supercompact and $\lambda > \kappa$ is a measurable cardinal that is a limit of Woodin cardinals.
    Let $U$ be a normal measure on $\lambda$ and let $g$ be $\Lev{\omega}{\lambda}$-generic over $V$.
    Then,
        \[
        \wp(\R_g) \cap \CDM^+(U,g) | \lambda^+ = \uB_g~.
        \]
\end{lemma}

Next, we use a $\CDM^+$-model at a supercompact to analyze $\CuB^+$.
The basic idea is the same as in \textcite{Steel2023GappoSargsyan}: we iterate the model that supports the $\CDM^+$-model until the $\CDM^+$-model of the final iterate is an initial segment of the target $\CuB^+$.
Two issues complicate this approach.
Firstly, we need that the $\CDM^+$-model over the final iterate contains all uB-sets.
Secondly, and this is a somewhat more daunting issue, the relevant Levy-collapse extension of the final iterate needs to have a sufficiently large $\omega_2$.
Steel handles both issues by assuming the existence of an $\omega_1+1$-iterable mouse with a measurable Woodin cardinal.
If we added an appropriate iterability assumption, like generic-UBH, we could adapt Steel's proof to our context by combining it with the Sealing argument of Müller-Sargsyan.
However, we aim to prove the weak Sealing theorem for $\CuB^+$ from large cardinal assumption alone.
We are able to resolve both issues by a stationary tower construction of Woodin (see the proof of Theorem 3.2.1 in \cite{Larson2004StationaryTower}).
The following lemma shows how the construction resolves our second issue, i.e.\ where the large local $\omega_2$ will come from. 

\begin{lemma}\label{large-omega2-lemma}
    Suppose $\kappa < \lambda$ are two Woodin cardinals. 
    Let $\mathbb{Q}_{<\kappa}$ be the countable tower below $\kappa$ and let $\mathbb{P}_{<\lambda}$ be the full stationary tower below $\lambda$.
    Suppose $G$ is $\mathbb{P}_{<\lambda}$-generic over $V$, and such that $G \cap \mathbb{Q}_{<\kappa}$ is $\mathbb{Q}_{<\kappa}$-generic over $V$.
    Let $i : V \to M$ be the stationary tower embedding associated to $G$, and assume that $i(\omega_1) = \kappa$.
    Then, for each $\alpha < \omega_2$, the generic $G$ contains (as an element) a stationary set of $X \prec H_{\kappa^+}$ such that
    \begin{enumerate}
        \item $\ot(X \cap \kappa) = \omega_1$, and
        \item $\ot(X \cap \kappa^+) \geq \alpha$.
    \end{enumerate}
\end{lemma}

\begin{proof}
    Let $G_0 = G \cap \mathbb{Q}_{<\kappa}$ and let $i_0 : V \to M_0$ be the associated elementary embedding.
    Note that there is a natural factor embedding $k : M_0 \to M$ given by $[f]_{G_0} \mapsto [f]_G$.
    We have $k(\kappa) = k(i_0(\omega_1)) = i(\omega_1) = \kappa$, and hence $k$ is the identity below $(\kappa^+)^{M_0} = \omega_2^{M_0}$.
    Since $\mathbb{Q}_{<\kappa}$ does not collapse $\kappa^+$, we have
        \[
        i(\alpha) = k \circ i_0 (\alpha) = i_0(\alpha) < \omega_2^{M_0} \leq \kappa^+
        \]
    for each $\alpha<\omega_2$.
    Now, simply note that $X = i[H_{\kappa^+}]$ is in $M$ and we have
        \begin{enumerate}
            \item $\ot(X \cap i(\kappa)) = \ot(i[\kappa]) = \kappa = \omega_1^M$, and
            \item $\ot(X \cap i(\kappa^+)) = \kappa^+ \geq i(\alpha)$ for all $\alpha < \omega_2$.
        \end{enumerate}
\end{proof}

\begin{definition}
    Suppose $U$ is a normal measure on $\kappa$ and $\theta > \kappa$ is sufficiently large.
    For a continuous sequence $\vec X = \langle X_\alpha \mid \alpha \leq \omega_1 \rangle$ of elementary submodels of $H_{\theta}$ with $U \in X_0$, we say that $\vec X$ is a \emph{$U$-based iteration} if for all $\alpha < \omega_1$, $X_\alpha$ is countable, $X_\alpha \subsetneq X_{\alpha+1}$ and 
        \[
        \min \bigr( \Ord \cap X_{\alpha +1} \setminus X_\alpha \bigl) \in \bigcap \{A \mid A \in U \cap X_{\alpha}\}~.
        \]
\end{definition}

\begin{remark}
    If $\langle X_\alpha \mid \alpha \leq \omega_1 \rangle$ is a $U$-based iteration, $X_{\alpha+1} \cap \kappa$ properly end-extends $X_\alpha \cap \kappa$ for all $\alpha < \omega_1$.
    In particular, $X_{\omega_1} \cap \kappa$ has order type $\omega_1$.
\end{remark}

\begin{lemma}\label{U-based-iter-existence}
    Suppose $|\uB| = \aleph_1$, there is a proper class of Woodin cardinals and $\kappa$ is a measurable Woodin cardinal that is good for the countable tower.
    Then, for any normal measure $U$ on $\kappa$ and for every $\alpha < \omega_2$, there is a $U$-based iteration with final model $X$ such that, in a totally proper forcing extension, there is a $\Lev{\omega}{\omega_1}$-generic $h$ over $M_X = \col(X)$ with $\uB^{M_X[h]} = \uB^V$ and $\omega_2^{M_X[h]} > \alpha$.
\end{lemma}

\begin{proof}
    Fix $U$, $\alpha < \omega_2$ and some large enough limit of Woodin cardinals $\theta > \kappa$ such that, for any generic $g$ over $V$ for a forcing of size $< \theta$ we have $\uB^{H_\theta[g]} = \Hom_\infty^{H_\theta[g]} = \uB^{V[g]}$.
    The following is a construction from the proof of Theorem 3.2.1 of \cite{Larson2004StationaryTower}. 
    \begin{claim}\label{U-based-iter-claim}
        There are stationary many $Y \prec H_{\theta}$ such that the following hold:
        \begin{enumerate}
            \item $Y$ is the final model $X_{\omega_1}$ of some $U$-based iteration, and 
            \item $Y$ catches every maximal $\mathbb{Q}_{<\kappa}$-antichain $A \in Y$.
        \end{enumerate}
    \end{claim}
    \begin{proof}[Proof of Claim \ref{U-based-iter-claim}]
        Fix some sufficiently large $\chi > \theta$.
        Take any function $F : (H_\theta)^{<\omega} \to H_\theta$ and let $X_0 \prec H_\chi$ be countable with $U,F \in X_0$.
        Pick $\kappa_0 \in \bigcap \{A \mid A \in U \cap X_0\}$ and set $X_0' = X_0[\kappa_0] = \{f(\kappa_0) \mid f \in X_0\}$.
        Now, pick a maximal antichain $A_0 \subseteq \mathbb{Q}_{<\kappa}$ in $X_0$.
        By the reflection Lemma 2.5.9 of \cite{Larson2004StationaryTower}, there is an inaccessible $\xi_0 > \kappa_0$ in $X_0'$ such that $A_0 \cap \mathbb{Q}_{<\xi_0}$ is semi-proper. 
        Using Lemma 2.5.4 of \cite{Larson2004StationaryTower} obtain a countable $X_1 \prec H_\chi$ such that $X_0' \subseteq X_1$, $X_1$ captures\footnote{We say that $X$ captures $A$ if there is some $p \in A \cap X$ such that $X \cap \bigcup p \in p$.} $A_0$, and $X_1 \cap \xi_0$ end extends $X_0' \cap \xi_0$.
        We continue with $X_1$, obtaining $\kappa_1, \xi_1 , X_2$ by the same construction.
        Then, $X_2$ captures some $A_1 \in X_1$ and $X_2$ still captures $A_0$, since $X_2 \cap \kappa_1$ end extends $X_1 \cap \kappa_1$.
        Continue like this at successor ordinals, take unions at limit ordinals, and make sure to take care of all maximal antichains that show up along the way by some book keeping.
        Then, the desired sequence is $\langle X_\alpha \cap H_\theta \mid \alpha \leq \omega_1 \rangle$.
    \end{proof}
    Let now $S$ be the stationary subset of $\wp(H_\theta)$ given by the above claim, let $\delta$ be a Woodin cardinal above $\theta$, and let $G$ be a generic over $V$ for the full stationary tower below $\delta$ such that $S \in G$.
    Note that $G_0 = G \cap \mathbb{Q}_{<\kappa}$ is generic for $\mathbb{Q}_{<\kappa}$, by Lemma 2.7.14 of \cite{Larson2004StationaryTower}.
    Let $i : V \to M$ be the stationary tower embedding induced by $G$, let $i_0 : V \to M_0$ be the stationary tower embedding induced by $G_0$, and let $k : M_0 \to M$ be the factor embedding as in the proof of Lemma \ref{large-omega2-lemma}.
    Since $Y \cap \kappa$ has order type $\omega_1$, for every $Y \in S$, we see that $i(\omega_1) = \kappa$, and thus Lemma \ref{large-omega2-lemma} applies.
    Note also that $\uB^M = \uB^{M_0}$.
    By Lemma 3.1.5 of \cite{Larson2004StationaryTower}, in a totally proper forcing extension of $M$, there is a $\Lev{\omega}{\kappa}$-generic $g$ over $H_\theta$ such that $(\Ord^{\omega})^{H_\theta[g]} = (\theta^\omega)^{M_0}$ (see Remark \ref{forcing-to-add-generic}; see also Lemma 3.1.5 of \cite{Larson2004StationaryTower}).
    Using the agreement on homogeneity systems and goodness of $\kappa$, we compute
        \[
        \uB^{H_\theta[g]} = \uB^{V[G_0]} = \uB^{M_0} ~.
        \]
    In particular, $i[H_\theta]$ is as desired, from the point of view of $M$.
    By elementarity, we find the desired $X \prec H_\theta$ in $V$.
\end{proof}

The proof of the following proposition illustrates already in a simpler setting how to prove the main theorem.

\begin{proposition}\label{chang-plus-prop}
    Suppose there is a supercompact cardinal.
    Suppose further there is a proper class $C$ of measurable Woodin cardinals such that each $\delta \in C$ is good for the countable tower in any forcing extension by a forcing of size $<\delta$.
    Then, letting $\mu_\alpha$ denote the club filter on $\wp_{\omega_1}(\alpha^\omega)$ and setting $\mu_\alpha' = \mu_\alpha \cap \CuB^+$, we have
    \begin{enumerate}
        \item $\CuB^+ \cap \wp(\R) = \uB$,
        \item for every $\alpha \in \Ord$, $\CuB^+ \models$ ``$\mu_\alpha'$ is a supercompactness measure'', and
        \item if $g$ is any generic over $V$,
            \[
            \CuB^+ \equiv_{\mathcal{L}_\uB} (\CuB^+)^{V[g]}~.
            \]
    \end{enumerate}
\end{proposition}

\begin{proof}
    If Clause 1 or Clause 2 were to fail, we would find $\gamma \in \Ord$ such that $\CuB^+ | \gamma$ witnesses this failure, i.e. $(\wp(\R) \cap \CuB^+ | \gamma) \setminus \uB \neq \emptyset$ or for some $\alpha < \gamma$ the restriction $\mu_\alpha \cap \CuB^+ | \gamma$ fails to be an ultrafilter.
    Fix a $\gamma$.
    Because we can force with a countably closed collapse if necessary, we may assume that $|\uB| = \aleph_1$ and $\gamma < \omega_2$.
    Thus, we can apply Lemma \ref{U-based-iter-existence} with $\alpha = \gamma$ and $U$ some normal measure on a sufficiently large measurable Woodin $\delta$.
    Let $\langle X_\alpha \mid \alpha \leq \omega_1 \rangle$ be the resulting $U$-based iteration, write $M_{\alpha}$ for the transitive collapse of $X_\alpha$, write $\sigma_\alpha : M_\alpha \to X_\alpha$ for the uncollapse map, set $\delta_\alpha = \sigma_\alpha^{-1}(\delta)$.
    Note that $\delta_{\omega_1} = \omega_1$.
    Take a generic $h$ over $M_{\omega_1}$ as in the statement of Lemma \ref{U-based-iter-existence}, and note that we find $h$ in a totally proper extension of $V$.
    Note also that the restriction $h_\alpha = h \rest \delta_\alpha$ is $\Lev{\omega}{\delta_\alpha}$-generic over $M_\alpha$.
    Hence, by lifting each $\sigma_\beta^{-1} \circ \sigma_\alpha$, we get a commutative system of embeddings 
        \[
        \langle i_{\alpha,\beta} : M_\alpha[h_\alpha] \to M_\beta[h_\beta] \mid \alpha \leq \beta \leq \omega_1 \rangle~.
        \]
    Given Lemma \ref{sc-measures-lemma} and Lemma \ref{main-chang-plus-lemma}, the following claim establishes that $\CuB^+ | \gamma$ does not witness an obstruction to Clause 1 or Clause 2.
    \begin{claim}\label{cp-is-cdmp-claim}
        Letting $\mathcal{C}$ be $\CDM^+(\sigma_{\omega_1}^{-1}(U),h) | \gamma$ over $M_{\omega_1}$, we have
            \[
            \mathcal{C} = \CuB^+ | \gamma
            \]
    \end{claim}
    \begin{proof}[Proof of Claim \ref{cp-is-cdmp-claim}]
        Note that $(\gamma^{\omega})^{M_{\omega_1}[h]} = (\gamma^\omega)^V$ and $\uB^{M_{\omega_1}[h]} = \uB^V$, by construction.
        Hence, it suffices to show that, for each $\alpha < \gamma$ and for every $A \subseteq \wp_{\omega_1}(\alpha^\omega)$ that is large according to the measure $(U_\alpha)^{\mathcal{C}}$, there is a club contained in $A$.
        It suffices to find such a club in $V[h]$, since this is a totally proper extension of $V$.\footnote{This is because $A$ is already in $V$, and if the complement of $A$ were stationary, it would remain so in the proper extension $V[h]$.}
        Fix $\alpha$ and $A$.
        Take $\beta < \omega_1$ such that for some $\bar \alpha, \bar A \in M_\beta[h_\beta]$, we have $i_{\beta,\omega_1}(\bar \alpha,\bar A) =(\alpha,A)$.
        Set $a_\beta = (\bar\alpha^\omega)^{M_\beta[h_\beta]}$ and $a_\xi = i_{\beta,\xi}(a_\beta)$.
        To finish the proof of the claim, note that, by the definition of the supercompactness measures of $\CDM^+$, $A$ contains the club
            \[
            \{i_{\xi,\omega_1}[a_\xi] \mid \xi \in [\beta,\omega_1)\}~.
            \]
    \end{proof}
    It remains to show that Claus 3 holds.
    Our argument is essentially just Woodin's proof of generic absoluteness for the Chang model, Theorem 3.1.6 and Corollary 3.1.7 of \cite{Larson2004StationaryTower}.
    The following claim suffices.
    \begin{claim}\label{chang-plus-wlw-claim}
        Let $\delta$ be a Woodin cardinal that is a limit of Woodin cardinals such that $\delta$ is good for the countable tower.
        Let $g$ be any $\Lev{\omega}{\delta}$-generic.
        Then,
            \[
            \CuB^+ \equiv_{\mathcal{L}_\uB} (\CuB^+)^{V[g]}~.
            \]
    \end{claim}
    \begin{proof}[Proof of Claim \ref{chang-plus-wlw-claim}]
        By homogeneity, it suffices to establish the desired elementary equivalence just for one $\Lev{\omega}{\delta}$-generic $g$.
        Fix a $\mathbb{Q}_{<\delta}$-generic $h$ over $V$.
        By Theorem 3.1.6 of \cite{Larson2004StationaryTower}, there is a $\Lev{\omega}{\delta}$-generic $g$, such that 
            \[
            (\Ord^{\omega})^{V[g]} = (\Ord^\omega)^{V[g][h]} = (\Ord^{\omega})^{V[h]} 
            \]
        and thus
            \[
            (\CuB^+)^{V[g]} = (\CuB^+)^{V[g][h]} = (\CuB^+)^{V[h]}~.
            \]
        Similarly, lettin $M$ be the stationary tower ultrapower induced by $h$, we have
            \[ 
            (\Ord^\omega)^M = (\Ord^\omega)^{V[h]} ~ \text{ and } ~ \uB^M = \uB^{V[h]} ~,
            \]
        and thus 
            \[
            (\CuB^+)^M = (\CuB^+)^{V[h]}~.
            \]
        In particular, the stationary tower embedding induced by $h$ witnesses the desired elementary equivalence.
    \end{proof}
    Since the claim applies in every forcing extension of $V$, we are done.
\end{proof}

We now give the proof of the main theorem.

\begin{proof}[Proof of Theorem \ref{chang-plus-weak-sealing-thm}]
    Let us start by showing that, for each generic $g$, we have
        \[
        V[g] \models \text{ ``$\CuB^+$ exists''} ~ \wedge ~ \CuB \cap \wp(\R) = \uB ~.
        \]
    As in the proof of Proposition \ref{chang-plus-prop}, it suffices to argue that, for no $\gamma < (\omega_2)^{V[g]}$, there is an issue in $(\CuB^+ | \gamma)^{V[g]}$.
    Fix $\gamma < \omega_2$.
    Fix two supercompacts $\kappa_0<\kappa_1$ and take a sufficiently supercompact ultrapower $j : V \to M$ at $\kappa_1$ so that
        \begin{itemize}
            \item $j(\kappa_1) > \gamma$,
            \item $g$ is generic over $M$,
            \item $\uB^{M[g]} = \uB_g$,
            \item $M[g]$ is countably closed in $V[g]$, and
            \item $(\CuB^+ | \gamma )^{M[g]} = (\CuB^+ | \gamma )^{V[g]}$.
        \end{itemize}
    Note that $j(\kappa_1)$ is good for the countable tower in $M[g]$ by \cite{Poveda2026UltimateL}.
    But now the argument from the proof of Proposition $\ref{chang-plus-prop}$ applies in $M[g]$, since $j(\kappa_1)$ is a measurable Woodin cardinal in that model. 
    It remains to establish the desired elementary equivalence for consecutive generics $g,h$.
    Take again a sufficiently supercompact ultrapower $j : V \to M$ at $\kappa_1$.
    This time we require
        \begin{itemize}
            \item $g$ and $g * h$ are generic over $M$
            \item $j(\kappa_1)$ is good for the countable tower in $M[g]$ and in $M[g * h]$,
            \item $\uB^{M[g]} = \uB_g$ and $(\uB)^{M[g*h]} = \uB_{g*h}$,
            \item $M[g]$ is countably closed in $V[g]$, and $M[g*h]$ in $V[g*h]$.
        \end{itemize}
    By countable closure, we have
        \[
        (\CuB^+)^{M[g]} = (\CuB^+)^{V[g]} ~ \text{ and } ~ (\CuB^+)^{M[g*h]} = (\CuB^+)^{V[g*h]} ~.
        \]
    Hence, by working with $M[g]$ and $M[g*h]$, we can again argue as in the proof of Proposition \ref{chang-plus-prop}.
    This concludes the proof.
\end{proof}

\paragraph{Use of artificial intelligence.}
The author used OpenAI's ChatGPT to review preliminary
versions of this paper and to locate relevant literature.
Two instances of its use deserve particular mention.
When the author was looking for elementary substructures satisfying the order-type requirements in the conclusion of Lemma~\ref{large-omega2-lemma} under sufficiently general hypotheses, ChatGPT was used to identify Woodin's stationary tower construction as a means of obtaining such substructures.
Furthermore, a ChatGPT review of an earlier version of the proof of Lemma~\ref{res-lemma2} revealed minor gaps and provided suggestions for closing them.
The author also used ChatGPT for proofreading and preparing bibliography entries.

\printbibliography

\end{document}